\documentclass[11pt,a4paper]{article}
\usepackage[T1]{fontenc}
\usepackage{lmodern}
\usepackage[margin=28mm]{geometry}
\usepackage{amsmath,amssymb,amsthm}
\usepackage[hidelinks]{hyperref}

\hypersetup{
  pdftitle={Blow-up rates for a variable-coefficient Riemann--Liouville fractional differential equation},
  pdfauthor={Satyam Narayan Srivastava}
}

\numberwithin{equation}{section}

\newtheorem{proposition}{Proposition}[section]
\newtheorem{theorem}[proposition]{Theorem}
\newtheorem{lemma}[proposition]{Lemma}
\theoremstyle{definition}
\newtheorem{definition}[proposition]{Definition}

\title{Blow-up rates for a variable-coefficient Riemann--Liouville
fractional differential equation}
\author{Satyam Narayan Srivastava\\[0.6em]
  \small Department of Quantitative Engineering, Faculty of Business and Management\\
  \small Brno University of Technology, Brno, Czech Republic\\
  \small \href{mailto:srivastava@vutbr.cz}{\texttt{srivastava@vutbr.cz}}\\[0.4em]
  \small Department of Mathematics and Statistics, Faculty of Science\\
  \small Masaryk University, Brno, Czech Republic\\
  \small \href{mailto:srivastava@math.muni.cz}{\texttt{srivastava@math.muni.cz}}
}
\date{}

\begin{document}
\maketitle

\begin{abstract}
		In this paper, we study the behavior of positive solutions of a
		variable-coefficient Riemann--Liouville fractional differential equation
		near their finite maximal existence time. Using a recent noncontinuability
		result of Bartu\v{s}ek and Do\v{s}l\'a \cite{BartusekDosla2026}, we first establish that the solution
		becomes unbounded as it approaches the right endpoint of its maximal
		interval. We then obtain upper and lower estimates describing its blow-up
		rate. The analysis is based on the corresponding Volterra integral equation,
		a continuation argument, and estimates of the associated memory term. The
		results show that variation in the coefficient affects the constants in the
		estimates but does not change the blow-up exponent.
		
		\end{abstract}



	\section{Introduction}
	\label{sec:introduction}
	
	The continuation of solutions beyond a finite endpoint is a classical
	problem in the qualitative theory of differential equations; see, for
	example, Wintner~\cite{Wintner1945} and
	Teschl~\cite[Section~2.6]{Teschl2012}. In classical
	continuation principle, a solution with a finite maximal endpoint must
	eventually leave every compact subset of the domain of the equation.
	Noncontinuable and singular solutions of higher-order nonlinear
	differential equations were studied by Kiguradze and
	Chanturia~\cite{KiguradzeChanturia1993}; see, in particular,
	Theorem~11.4 and Section~16.4. Further conditions for the existence of
	unbounded noncontinuable solutions were obtained by
	Bartu\v{s}ek~\cite{Bartusek2006}. More recently, Bartu\v{s}ek and
	Do\v{s}l\'a~\cite{BartusekDosla2026} studied the Riemann--Liouville
	fractional equation
	\begin{equation}
		\label{eq:BD-general}
		D_{0+}^{\alpha}x(t)=q(t)f(x(t)),
		\qquad n-1<\alpha\leq n,\quad n\geq2.
	\end{equation}
	They established sufficient conditions for completely increasing
	solutions of~\eqref{eq:BD-general} to be noncontinuable. For the
	corresponding Cauchy problem, their Corollary~2 shows that, under a
	same sign condition on the fractional initial data and a suitable
	lower bound on $q$, every solution is noncontinuable. The asymptotic
	behavior of these solutions was left as an open problem in
	\cite{BartusekDosla2026}.
	
Motivated by this open problem, we consider the case $1<\alpha\leq2$, $\lambda>1$, $b>0$. Let $q:[0,\infty)\to(0,\infty)$ be continuous. We study the
	Riemann--Liouville fractional initial value problem
	\begin{equation}
		\label{e1}
		\begin{cases}
			D_{0+}^{\alpha}x(t)
			=q(t)|x(t)|^{\lambda-1}x(t),& t>0,\\[1mm]
			\displaystyle\lim_{t\to0^+}t^{2-\alpha}x(t)=0,\\[2mm]
			\displaystyle\lim_{t\to0^+}
			\frac{d}{dt}I_{0+}^{2-\alpha}x(t)=b.
		\end{cases}
	\end{equation}
	Here $D_{0+}^{\alpha}$ and $I_{0+}^{2-\alpha}$ denote the
	Riemann--Liouville fractional derivative and integral, respectively.
	When $\alpha=2$, we use the convention $I_{0+}^{0}x=x$. The expression $|u|^{\lambda-1}u$ is used instead of $u^\lambda$
	because it is real-valued for every $u\in\mathbb{R}$, including the
	case in which $\lambda$ is not an integer. The function $f(u)=|u|^{\lambda-1}u$
	is continuous on $\mathbb{R}$ and satisfies
	\[
	f(u)u=|u|^{\lambda+1}>0\quad (u\neq0),
	\qquad
	|f(u)|=|u|^\lambda.
	\]
	
	We further assume that there exist constants $M>0$ and $t_0>0$ such
	that
	\begin{equation}
		\label{eq:q-BD}
		q(t)\geq Mt^{-1-\lambda(\alpha-1)},
		\qquad t\geq t_0.
	\end{equation}
	The assumptions on $q$ and $f$ verify hypothesis {\rm(H2)} of
	\cite{BartusekDosla2026}, while~\eqref{eq:q-BD} is condition~(25)
	there. Moreover, for $n=2$, the fractional initial data contain only
	the constant $b_1$, which in~\eqref{e1} is given by $b_1=b>0$.
	Therefore, \cite[Corollary~2]{BartusekDosla2026} gives the following
	result.
	
	\begin{proposition}\label{prop:noncontinuability}
		Problem~\eqref{e1} has at least one solution, and every solution
		$x$ is positive and noncontinuable. If $(0,T_b)$ is the maximal
		interval of existence of $x$, then $0<T_b<\infty$
		and
		\[
		x(t)>0,\qquad
		x_1(t)>0,\qquad
		x_1'(t)>0,
		\qquad t\in(0,T_b),
		\]
		where $x_1(t)=I_{0+}^{2-\alpha}x(t)$.
	\end{proposition}
	
	By Proposition~\ref{prop:noncontinuability}, $x(t)>0$, $t\in(0,T_b)$. Therefore, \(|x(t)|=x(t)\), and hence
	\[
	|x(t)|^{\lambda-1}x(t)
	=
	x(t)^{\lambda-1}x(t)
	=
	x(t)^\lambda.
	\]
	Thus, on the maximal interval \((0,T_b)\), equation~\eqref{e1}
	can be written as
	\begin{equation}
		\label{eq:positive-equation}
		D_{0+}^{\alpha}x(t)=q(t)x(t)^\lambda.
	\end{equation}

	
	The aim of this paper is to describe the behavior of the positive
	solution of~\eqref{e1} near its finite maximal endpoint. We first show
	that
	\[
	\lim_{t\to T_b^-}x(t)=+\infty.
	\]
	Thus, noncontinuability at $T_b$ is caused by blow-up of the solution
	itself. We then prove that there exist constants $c,C>0$ such that
	\[
	c(T_b-t)^{-\alpha/(\lambda-1)}
	\leq x(t)\leq
	C(T_b-t)^{-\alpha/(\lambda-1)}
	\]
	for all $t$ sufficiently close to $T_b$. Consequently, the coefficient
	$q$ affects the constants in the estimates, whereas the blow-up
	exponent remains $\alpha/(\lambda-1)$.

	The paper is organized as follows. The next Section 2 recalls the
	fractional operators and establishes the equivalent Volterra formulation.
	In
	Section~\ref{sec:main-results}, we first prove that the solution tends
	to infinity at its finite maximal endpoint and then establish the
	two-sided estimates for its blow-up rate. 

\section{Preliminaries}	
	We recall the following standard definitions; see, for example,
	\cite{Podlubny1999,KilbasSrivastavaTrujillo2006}.
	
\begin{definition}
	Let $\rho>0$, $T>0$, and $v\in L^1(0,T)$. The
	left-sided Riemann--Liouville fractional integral of order
	$\rho$ is defined by
	\[
	(I_{0+}^{\rho}v)(t)
	:=
	\frac{1}{\Gamma(\rho)}
	\int_0^t(t-s)^{\rho-1}v(s)\,ds,
	\qquad 0<t<T,
	\]
	whenever the integral exists.
\end{definition}
	
\begin{definition}
	Let $1<\alpha\leq2$, $T>0$, and let $x\in L^1(0,T)$
	be such that $I_{0+}^{2-\alpha}x$
 has an absolutely continuous first derivative on $[0,T]$.
	The left-sided Riemann--Liouville fractional derivative of
	order $\alpha$ is defined by
	\[
	(D_{0+}^{\alpha}x)(t)
	:=
	\frac{d^2}{dt^2}
	\bigl(I_{0+}^{2-\alpha}x\bigr)(t),
	\qquad\text{for almost every }t\in(0,T).
	\]
	For $\alpha=2$, we use the convention
	$I_{0+}^{0}x=x$, so that $D_{0+}^{2}x=x''$.
\end{definition}

Set
\[
x_1(t):=I_{0+}^{2-\alpha}x(t).
\]
By a solution of problem~\eqref{e1} on $(0,T)$ we mean a
real-valued continuous function \(x\) defined on \((0,T)\) such
that \(D_{0+}^{\alpha}x\) exists on \((0,T)\), and the
differential equation and the initial conditions in~\eqref{e1}
are satisfied.
	We recall the identities
	\begin{equation}
		\label{eq:power-rule}
		I_{0+}^{\rho}t^{\beta-1}
		=\frac{\Gamma(\beta)}{\Gamma(\beta+\rho)}
		t^{\beta+\rho-1},
		\qquad \rho,\beta>0,
	\end{equation}
	and $I_{0+}^{\rho}I_{0+}^{\sigma}=I_{0+}^{\rho+\sigma}$.

	\begin{lemma}
		\label{lem:volterra}
		Let $0<T<\infty$ and put $F(u)=|u|^{\lambda-1}u$. Suppose that
		\[
		qF(x)\in L^1(0,T_0)
		\qquad\text{for every }T_0\in(0,T).
		\]
		Then $x$ solves~\eqref{e1} on $(0,T)$ if and only if
		\begin{equation}
			\label{eq:volterra-general}
			x(t)=\frac{b}{\Gamma(\alpha)}t^{\alpha-1}
			+\frac{1}{\Gamma(\alpha)}
			\int_0^t(t-s)^{\alpha-1}q(s)F(x(s))\,ds.
		\end{equation}
		In particular, if $x>0$, then
		\begin{equation}
			\label{eq:volterra-positive}
			x(t)=\frac{b}{\Gamma(\alpha)}t^{\alpha-1}
			+\frac{1}{\Gamma(\alpha)}
			\int_0^t(t-s)^{\alpha-1}q(s)x(s)^\lambda\,ds.
		\end{equation}
	\end{lemma}
	
	\begin{proof}
		We take $h(t)=q(t)F(x(t))$. If $D_{0+}^{\alpha}x=h$, the standard
		inversion formula gives
		\begin{equation}
			\label{eq:inversion}
			x(t)=I_{0+}^{\alpha}h(t)+c_1t^{\alpha-1}+c_2t^{\alpha-2}.
		\end{equation}
		Since $h$ is integrable near zero,
		\[
		\left|t^{2-\alpha}I_{0+}^{\alpha}h(t)\right|
		\leq \frac{t}{\Gamma(\alpha)}\int_0^t|h(s)|\,ds
		\longrightarrow0.
		\]
		The first initial condition applied to~\eqref{eq:inversion} yields $c_2=0$.
		Applying $I_{0+}^{2-\alpha}$ and using~\eqref{eq:power-rule}, we find
		\[
		I_{0+}^{2-\alpha}x(t)=I_{0+}^{2}h(t)+c_1\Gamma(\alpha)t.
		\]
		After differentiation,
		\[
		\frac{d}{dt}I_{0+}^{2-\alpha}x(t)
		=\int_0^t h(s)\,ds+c_1\Gamma(\alpha).
		\]
		The second initial condition gives $c_1=b/\Gamma(\alpha)$ and hence
		\eqref{eq:volterra-general}.
		
		Conversely, applying $I_{0+}^{2-\alpha}$ to
		\eqref{eq:volterra-general} gives
		\[
		I_{0+}^{2-\alpha}x(t)=bt+I_{0+}^{2}h(t).
		\]
		Two differentiations recover $D_{0+}^{\alpha}x=h$ almost everywhere.
		The two limits at zero follow from the preceding estimates. This proves the
		equivalence; the positive form follows from $F(x)=x^\lambda$.
	\end{proof}
	
\begin{lemma}\label{lem:monotonicity}
	Let $x$ be a solution of problem~\eqref{e1} on its maximal
	interval $(0,T_b)$. Then $x$ is strictly increasing on
	$(0,T_b)$. Moreover,
	\begin{equation}
		\label{eq:derivative-volterra}
		x'(t)
		=
		\frac{b}{\Gamma(\alpha-1)}t^{\alpha-2}
		+
		\frac{1}{\Gamma(\alpha-1)}
		\int_0^t
		(t-s)^{\alpha-2}q(s)x(s)^\lambda\,ds,
		\qquad t\in(0,T_b).
	\end{equation}
\end{lemma}

\begin{proof}
	By Proposition~\ref{prop:noncontinuability}, $x(t)>0$, $t\in(0,T_b)$.
	We first verify the integrability condition required in
	Lemma~\ref{lem:volterra}.
	The differential equation in \eqref{e1} gives
	\[
	x_1''(t)
	=
	D_{0+}^{\alpha}x(t)
	=
	q(t)x(t)^\lambda.
	\]
	Fix $T_0\in(0,T_b)$. For every
	$\varepsilon\in(0,T_0)$, the fundamental theorem of calculus
	gives
	\[
	\int_\varepsilon^{T_0}q(s)x(s)^\lambda\,ds
	=
	x_1'(T_0)-x_1'(\varepsilon).
	\]
	Since $\lim_{\varepsilon\to0^+}x_1'(\varepsilon)=b$, letting $\varepsilon\to0^+$ yields
	\[
	\int_0^{T_0}q(s)x(s)^\lambda\,ds
	=
	x_1'(T_0)-b<\infty.
	\]
	Here the integral is nonnegative because
	$q(s)>0$ and $x(s)>0$. Therefore, $qx^\lambda\in L^1(0,T_0)$.
	As $T_0\in(0,T_b)$ was arbitrary, the integrability condition
	in Lemma~\ref{lem:volterra} is satisfied on every compact
	subinterval ending before $T_b$.
	
	It follows from Lemma~\ref{lem:volterra} that
	\begin{equation}
		\label{eq:volterra-for-monotonicity}
		x(t)
		=
		\frac{b}{\Gamma(\alpha)}t^{\alpha-1}
		+
		\frac{1}{\Gamma(\alpha)}
		\int_0^t
		(t-s)^{\alpha-1}q(s)x(s)^\lambda\,ds.
	\end{equation}
	It follows from~\eqref{eq:volterra-for-monotonicity} that $x(t)$ is
	increasing and hence bounded in a right neighborhood of zero.
	Therefore, since $\alpha>1$, the integral in
	\eqref{eq:derivative-volterra} is convergent.
	Differentiating~\eqref{eq:volterra-for-monotonicity}, we obtain
	\begin{align*}
		x'(t)
		&=
		\frac{b(\alpha-1)}{\Gamma(\alpha)}
		t^{\alpha-2} +
		\frac{\alpha-1}{\Gamma(\alpha)}
		\int_0^t
		(t-s)^{\alpha-2}q(s)x(s)^\lambda\,ds.
	\end{align*}
	We obtain~\eqref{eq:derivative-volterra}. Finally, since $b>0$, $q(s)>0$, $x(s)>0$,
	both terms on the right-hand side of
	\eqref{eq:derivative-volterra} are nonnegative, and the first
	term is strictly positive. Hence $x'(t)>0$, $t\in(0,T_b)$. Therefore, $x$ is strictly increasing on $(0,T_b)$.
\end{proof}
	
	We now establish the main results of the paper. We first show that
	the finite maximal endpoint obtained from
	\cite[Corollary~2]{BartusekDosla2026} is an actual blow-up time.
	We then determine the two-sided growth rate of the solution near this
	endpoint.
	
	\section{Main results}
	\label{sec:main-results}
	
	\subsection{Blow-up at the maximal endpoint}
	\label{subsec:actual-blowup}
\begin{theorem}\label{thm:actual-blowup}
	Let $x$ be a solution of problem~\eqref{e1}, and let
	$(0,T_b)$ be its maximal interval of existence. Then
	\[
	\lim_{t\to T_b^-}x(t)=+\infty.
	\]
\end{theorem}
	
	\begin{proof}
	By Proposition~\ref{prop:noncontinuability}, we have
	\(0<T_b<\infty\), and by Lemma~\ref{lem:monotonicity},
	\(x\) is positive and strictly increasing on \((0,T_b)\).
	Consequently, the limit
	\[
	L:=\lim_{t\to T_b^-}x(t)
	\]
	exists in \((0,\infty]\).

	Assume that $L<\infty$. It follows from
	\eqref{eq:volterra-general} and the fact that $x$ is bounded in a
	right neighborhood of $t=0$ that $\lim_{t\to0^+}x(t)=0$.
	We therefore set $x(0)=0$ and $x(T_b)=L$. Then
	$x\in C[0,T_b]$. Taking limit in~\eqref{eq:volterra-positive}
		by dominated convergence yields
		\begin{equation}
			\label{eq:endpoint-identity}
			L=\frac{b}{\Gamma(\alpha)}T_b^{\alpha-1}
			+\frac{1}{\Gamma(\alpha)}
			\int_0^{T_b}(T_b-s)^{\alpha-1}q(s)x(s)^\lambda\,ds.
		\end{equation}
		For $t\geq T_b$, define
		\[
		H(t):=\frac{b}{\Gamma(\alpha)}t^{\alpha-1}
		+\frac{1}{\Gamma(\alpha)}
		\int_0^{T_b}(t-s)^{\alpha-1}q(s)x(s)^\lambda\,ds.
		\]
		Then $H$ is continuous near $T_b$ and $H(T_b)=L$. Fix $R>0$ and let
		\[
		\mathcal B_R=
		\{u\in C[T_b,T_b+\delta]:\|u-L\|_\infty\leq R\}.
		\]
		On this set, $|F(u)|\leq M_R$ and
		$|F(u)-F(v)|\leq K_R|u-v|$ for suitable $M_R,K_R>0$.
	We denote
		\[
		Q_\delta:=\max_{T_b\leq s\leq T_b+\delta}q(s)
		\]
		and define
		\[
		(\mathcal Tu)(t)=H(t)+\frac{1}{\Gamma(\alpha)}
		\int_{T_b}^t(t-s)^{\alpha-1}q(s)F(u(s))\,ds.
		\]
		By continuity of $H$ at $T_b$, and by reducing $\delta$ if necessary,
		\[
		\sup_{T_b\leq t\leq T_b+\delta}|H(t)-L|
		+\frac{Q_\delta M_R\delta^\alpha}{\Gamma(\alpha+1)}\leq R
		\]
		and
		\[
		\frac{Q_\delta K_R\delta^\alpha}{\Gamma(\alpha+1)}<1.
		\]
		Consequently, $\mathcal T$ maps $\mathcal B_R$ into itself and is a
		contraction. Its fixed point, joined to $x$ at $T_b$, satisfies
		\eqref{eq:volterra-general} beyond $T_b$. Lemma~\ref{lem:volterra} then
		produces a continuation of the original solution, a contradiction. Hence
		$L=+\infty$.
	\end{proof}

	\subsection{Two-sided estimates of the blow-up rate}
	\label{subsec:rate}
	
	Set
	\begin{equation}
		\label{eq:mu}
		\mu:=\frac{\lambda-1}{\alpha}.
	\end{equation}
	Since $q$ is positive and continuous on $[0,T_b]$, the constants
	\begin{equation}
		\label{eq:q-bounds}
		q_-:=\min_{0\leq s\leq T_b}q(s)>0,
		\qquad
		q_+:=\max_{0\leq s\leq T_b}q(s)<\infty
	\end{equation}
	are well defined.
	
	\begin{theorem}
		\label{thm:two-sided}
		There exist constants $c,C>0$ and $t_*\in(0,T_b)$ such that
		\begin{equation}
			\label{eq:two-sided}
			c(T_b-t)^{-\alpha/(\lambda-1)}
			\leq x(t)\leq
			C(T_b-t)^{-\alpha/(\lambda-1)},
			\qquad t_*\leq t<T_b.
		\end{equation}
		Equivalently,
		\begin{equation}
			\label{eq:liminf-limsup}
			0<\liminf_{t\to T_b^-}
			(T_b-t)^{\alpha/(\lambda-1)}x(t)
			\leq
			\limsup_{t\to T_b^-}
			(T_b-t)^{\alpha/(\lambda-1)}x(t)<\infty.
		\end{equation}
	\end{theorem}
	
	\begin{proof}
		We first prove the upper estimate. Fix $t_0\in(0,T_b)$ and write
		$X_0=x(t_0)$. For $n\geq0$, let $t_n$ be determined by
		\[
		x(t_n)=2^nX_0.
		\]
 Theorem~\ref{thm:actual-blowup} shows that $t_n\uparrow T_b$.
		From~\eqref{eq:volterra-positive}, monotonicity, and
		$q(s)\geq q_-$,
		\[
		x(t_{n+1})
		\geq\frac{q_-x(t_n)^\lambda}{\Gamma(\alpha+1)}
		(t_{n+1}-t_n)^\alpha.
		\]
		Since $x(t_{n+1})=2x(t_n)$, we obtain
		\[
		t_{n+1}-t_n
		\leq A x(t_n)^{-\mu},
		\ \textnormal{where} \
		A=\left(\frac{2\Gamma(\alpha+1)}{q_-}\right)^{1/\alpha}.
		\]
		Summing these inequalities gives
		\[
		T_b-t_0
		\leq
		\frac{A}{1-2^{-\mu}}X_0^{-\mu}.
		\]
		As $t_0$ was arbitrary,
		\begin{equation}
			\label{eq:upper-rate}
			x(t)\leq C(T_b-t)^{-1/\mu},
			\qquad
			C:=\left(\frac{A}{1-2^{-\mu}}\right)^{1/\mu}.
		\end{equation}
		
		For the reverse estimate, choose $t_*\in(0,T_b)$ so close to $T_b$ that
		\begin{equation}
			\label{eq:tstar}
			x(t)\geq1,
			\qquad x(t)^{-\mu}<t,
			\qquad t_*\leq t<T_b.
		\end{equation}
		Fix such a $t$ and put $h=x(t)^{-\mu}$. Split the integral in
		\eqref{eq:derivative-volterra} at $t-h$. After splitting, for the first part of integral, we obtain
		\begin{align*}
			\int_0^{t-h}(t-s)^{\alpha-2}q(s)x(s)^\lambda\,ds
			&\leq \frac1h
			\int_0^t(t-s)^{\alpha-1}q(s)x(s)^\lambda\,ds\\
			&\leq \frac{\Gamma(\alpha)}h x(t),
		\end{align*}
		where the last inequality follows from~\eqref{eq:volterra-positive}.
		For the second part, monotonicity and $q(s)\leq q_+$ yield
		\[
		\int_{t-h}^t(t-s)^{\alpha-2}q(s)x(s)^\lambda\,ds
		\leq \frac{q_+}{\alpha-1}h^{\alpha-1}x(t)^\lambda.
		\]
		Substitution in~\eqref{eq:derivative-volterra} gives
		\[
		x'(t)\leq
		\frac{b}{\Gamma(\alpha-1)}t^{\alpha-2}
		+(\alpha-1)\frac{x(t)}h
		+\frac{q_+}{\Gamma(\alpha)}h^{\alpha-1}x(t)^\lambda.
		\]
		The choice of $h$ balances the last two terms:
		\[
		\frac{x(t)}h=x(t)^{1+\mu},
		\qquad
		h^{\alpha-1}x(t)^\lambda=x(t)^{1+\mu}.
		\]
		Using~\eqref{eq:tstar}, we arrive at
		\begin{equation}
			\label{eq:derivative-bound}
			x'(t)\leq Kx(t)^{1+\mu},
			\qquad t_*\leq t<T_b,
		\end{equation}
		where one may take $K=\frac{bt_*^{\alpha-2}}{\Gamma(\alpha-1)}
		+(\alpha-1)+\frac{q_+}{\Gamma(\alpha)}$.
		Let $z(t)=x(t)^{-\mu}$. From~\eqref{eq:derivative-bound},
		\[
		z'(t)=-\mu x(t)^{-\mu-1}x'(t)\geq-\mu K.
		\]
		Integrating from $t$ to $r<T_b$ and then letting $r\to T_b^-$ give $x(t)^{-\mu}\leq\mu K(T_b-t)$.
		Thus
		\begin{equation}
			\label{eq:lower-rate}
			x(t)\geq c(T_b-t)^{-1/\mu},
			\qquad
			c:=(\mu K)^{-1/\mu}.
		\end{equation}
		Since $1/\mu=\alpha/(\lambda-1)$, estimates
		\eqref{eq:upper-rate} and~\eqref{eq:lower-rate} prove
		\eqref{eq:two-sided}. Multiplication by
		$(T_b-t)^{\alpha/(\lambda-1)}$ gives
		\eqref{eq:liminf-limsup}.
	\end{proof}

\end{document}